\documentclass[11pt,a4paper]{amsart}
\usepackage[T1]{fontenc}
\usepackage{lmodern}
\usepackage[expansion=false]{microtype}
\usepackage[margin=26mm,headsep=6mm]{geometry}
\usepackage{amsmath,amssymb,mathtools,enumitem}
\usepackage{tikz}
\usetikzlibrary{arrows.meta,calc}
\definecolor{positive}{HTML}{DAF0E7}
\definecolor{negative}{HTML}{B6D7EF}
\definecolor{ink}{HTML}{132F46}
\definecolor{bound}{HTML}{164665}
\definecolor{blueedge}{HTML}{205476}
\definecolor{rem}{HTML}{F7D9B2}
\definecolor{edgeink}{HTML}{923C12}
\usepackage[bookmarksopen=true,colorlinks,linkcolor=bound,citecolor=bound,urlcolor=bound]{hyperref}
\usepackage{bookmark}
\usepackage{needspace}
\hypersetup{pdftitle={Two-plane rigidity and regularity at branch points for the p-Bernoulli functional},
pdfauthor={Masoud Bayrami},
pdfsubject={Regularity at two-phase points and classification of Lipschitz global minimizers},
pdfkeywords={two-phase Bernoulli problem, p-Laplacian, perimeter, branch point}}
\newtheorem{theorem}{Theorem}[section]
\newtheorem{proposition}[theorem]{Proposition}
\newtheorem{lemma}[theorem]{Lemma}
\newtheorem{corollary}[theorem]{Corollary}
\theoremstyle{remark}

\numberwithin{equation}{section}
\newcommand{\R}{\mathbb R}
\newcommand{\HH}{\mathcal H}
\newcommand{\TP}{\Gamma_{\mathrm{TP}}}
\newcommand{\J}{J_p}
\newcommand{\ind}{\chi}
\newcommand{\dd}{\,\mathrm d}
\newcommand{\lap}{\Delta_p}
\newcommand{\ve}{\varepsilon}
\newcommand{\cl}[1]{\overline{#1}}
\newcommand{\proofstep}[1]{\par\Needspace{3\baselineskip}\addvspace{.55\baselineskip}\noindent{\normalfont\bfseries #1.}\enspace\ignorespaces}
\DeclareMathOperator{\dist}{dist}
\DeclareMathOperator{\diver}{div}
\DeclareMathOperator{\spt}{spt}
\DeclareMathOperator{\Lip}{Lip}
\newcommand{\doi}[1]{\href{https://doi.org/#1}{\nolinkurl{#1}}}

\setlist[enumerate]{leftmargin=2em,label=\textup{(\roman*)},topsep=4pt,itemsep=3pt}
\allowdisplaybreaks[1]
\begin{document}
\title[Two-plane rigidity at branch points]{Two-plane rigidity and regularity at branch points for~the~$p$-Bernoulli functional}
\author{Masoud Bayrami}
\address{Department of Mathematical Sciences, Sharif University of Technology, P.O. Box 11365-9415, Tehran, Iran}
\email{masoud.bayrami1990@sharif.edu}
\date{December 17, 2026}

\begin{abstract}
We study the scalar two-phase $p$-Bernoulli functional with positive, possibly unequal, phase costs. In every dimension $n\ge2$ and for every $1<p<\infty$, we prove that a globally Lipschitz global minimizer whose phases meet is a two-plane. For local minimizers, both free boundaries are $C^{1,\eta}$ near every two-phase point for each $0<\eta<1/3$. At each branch point the blow-up is unique and has the prescribed Bernoulli slopes. The main step is to find an interior two-phase point. In its absence, the gradient in each phase is bounded by the corresponding Bernoulli slope. A truncation then shows that locally removing part of either phase cannot decrease its perimeter. We prove that two disjoint open sets satisfying this inequality share a boundary of positive surface measure near every contact. Ordered perimeter minimizers allow us to apply the strict maximum principle even at singular contacts.
\end{abstract}
\maketitle

\section{Introduction}\label{intro}
At a branch point of a two-phase minimizer, the positive and negative phases meet, yet the zero set occupies positive volume in every neighborhood. Can this separation persist under blow-up? We show that every blow-up is a two-plane and that the two free boundaries meet tangentially. The argument applies to every $1<p<\infty$ and uses a perimeter comparison for the individual phases.

\begin{figure}[htbp]
\centering
\begin{tikzpicture}[x=1cm,y=1cm,>=Latex, every node/.style={font=\small}]
 \def\uppertrace{(-5.65,0) -- (0,0) .. controls (1.9,0) and (3.4,.4) .. (5.65,1.08)}
 \def\lowertrace{(-5.65,0) -- (0,0) .. controls (1.9,0) and (3.4,-.4) .. (5.65,-1.08)}
 \fill[positive] \uppertrace -- (5.65,1.54) -- (-5.65,1.54) -- cycle;
 \fill[negative] \lowertrace -- (5.65,-1.54) -- (-5.65,-1.54) -- cycle;
 \draw[bound,thick] \uppertrace;
 \draw[bound,thick] \lowertrace;
 \draw[black!55,thin] (-5.65,-1.54) rectangle (5.65,1.54);
 \draw[ink,densely dashed] (-3.03,0) circle (.78);
 \draw[ink,densely dashed] (0,0) circle (1.18);
 \fill[ink] (-3.03,0) circle (1.7pt) (0,0) circle (1.7pt);
 \node[above left] at (-3.03,0) {$w$};
 \node[above left] at (0,0) {$z$};
 \node at (-1.66,1.05) {$C_+$};
 \node at (-1.66,-1.05) {$C_-$};
 \node at (4.38,0) {$u=0$};
 \node[above] at (2.62,.65) {$x_n=f_+(x')$};
 \node[below] at (2.62,-.65) {$x_n=f_-(x')$};
\end{tikzpicture}
\caption{A section through two contacts. The upper and lower graphs bound $C_+$ and $C_-$, respectively. Near $w$ the graphs coincide. At $z$ they have a common tangent but separate to the right. Every ball about $z$ contains a part of the zero set of positive volume, although its density at $z$ is zero.}\label{branchfig}
\end{figure}
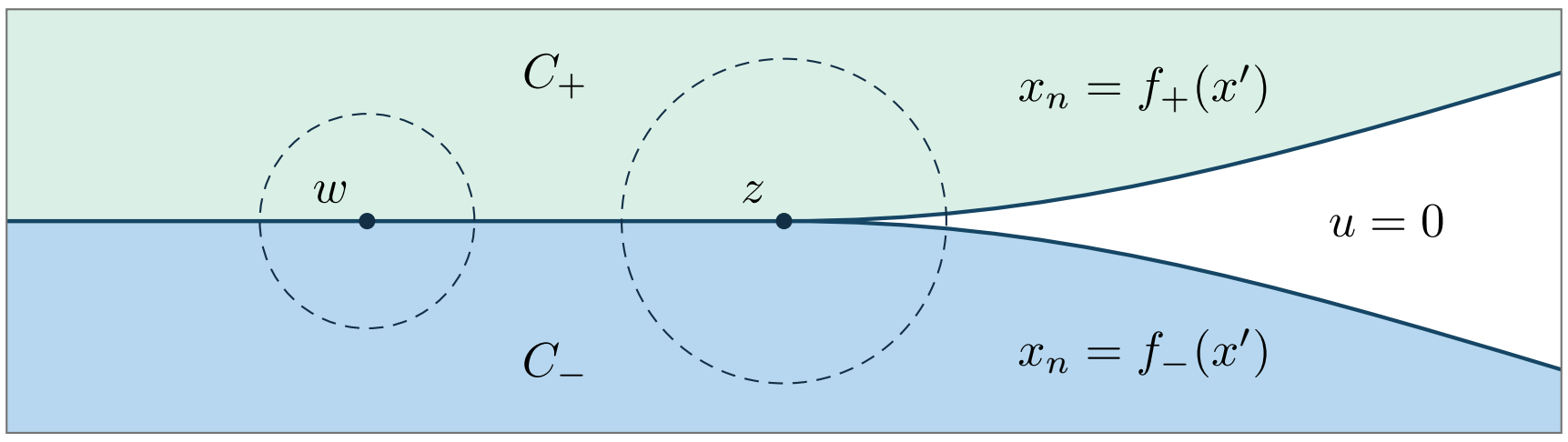

Let $D\subset\R^n$ be open, $n\ge2$, and fix $1<p<\infty$ and $\lambda_+,\lambda_->0$. For a real-valued function $v\in W^{1,p}(B)$ on a ball $B\Subset D$, consider
\begin{equation}\label{energy}
 \J(v;B)=\int_B\left(|\nabla v|^p+
 (p-1)\lambda_+^p\ind_{\{v>0\}}+
 (p-1)\lambda_-^p\ind_{\{v<0\}}\right)\dd x .
\end{equation}
Neither phase cost is charged on $\{v=0\}$. The factor $p-1$ makes $\lambda_+$ and $\lambda_-$ the respective one-phase Bernoulli slopes. A local minimizer is a function $u\in W^{1,p}_{\rm loc}(D)$ such that
\[
           \J(u;B)\le \J(v;B)
     \qquad\text{whenever }B\Subset D,\quad v-u\in W^{1,p}_0(B).
\]
We call $u$ a global minimizer when $D=\R^n$. We work with the locally Lipschitz representative of $u$ \cite{BF24} and write
\[
       u^\pm=\max\{\pm u,0\},\qquad C_\pm=\{\pm u>0\},\qquad
       \TP=\partial C_+\cap\partial C_- .
\]
Boundaries are taken relative to $D$. A point $z\in\TP$ is an \emph{interior two-phase point} if
\[
              |B_r(z)\cap\{u=0\}|=0
                 \qquad\text{for some }B_r(z)\Subset D .
\]
The remaining points of $\TP$ are called \emph{branch points}. Here the word \emph{interior} refers to the volume of the zero set in a ball. At a branch point this volume is positive at every scale, even when the fraction of the ball occupied by the zero set tends to zero. Figure~\ref{branchfig} illustrates the distinction.

\subsection{Two-plane rigidity and local regularity}
The variational theory of two-phase free boundaries goes back to Alt, Caffarelli and Friedman \cite{ACF}, who studied a quadratic energy and the jump of the squared gradient across the free boundary. For the quadratic case of \eqref{energy}, De Philippis, Spolaor and Velichkov \cite{DPSV} proved regularity of both free boundaries near every two-phase point, including branch points.

For general $p$, Bayrami and Fotouhi \cite{BF24} proved local Lipschitz continuity and showed that flatness at one scale suffices for regularity. Their subsequent work \cite{BF26} classified globally Lipschitz viscosity solutions with an interior two-phase point and proved regularity at two-phase points where the zero set has lower density zero. The latter condition can hold at a branch point, but it is not part of the definition.

It remains to exclude the possibility that the phases of a globally Lipschitz global minimizer meet and that every contact is a branch point. We do so without assuming that blow-ups are homogeneous. Throughout the proof, both phases are rescaled by the same factor. Independent changes in their amplitudes would change the relative weights of their Dirichlet energies.

\Needspace{7\baselineskip}
For a unit vector $e$ we call
\begin{equation}\label{plane}
  H_{a,b,e}(x)=a(x\cdot e)^+-b(x\cdot e)^-
\end{equation}
an \emph{admissible two-plane} if
\begin{equation}\label{law}
   a\ge\lambda_+,\qquad b\ge\lambda_-,\qquad
                 a^p-b^p=\lambda_+^p-\lambda_-^p .
\end{equation}
We call the plane \emph{critical} when $a=\lambda_+$ and $b=\lambda_-$.

\begin{theorem}\label{main}
Let $n\ge2$, $1<p<\infty$ and $\lambda_\pm>0$.
\begin{enumerate}
\item If $u$ is a globally Lipschitz global minimizer of \eqref{energy} and $z\in\TP$, then
\[
                   u(x)=H_{a,b,e}(x-z)
                 \qquad\text{for all }x\in\R^n
\]
for some admissible two-plane.
\item If $u$ is a local minimizer and $z\in\TP$, the boundaries of $C_+$ and $C_-$ are locally ordered $C^{1,\eta}$ graphs near $z$ for every $0<\eta<1/3$. They have a common tangent plane at $z$, and
\begin{equation}\label{density}
              \frac{|B_r(z)\cap\{u=0\}|}{|B_r|}
                     \le C_{z,\eta}\,r^\eta
                 \qquad (0<r<r_{z,\eta}) .
\end{equation}
The blow-up at $z$ is unique and is an admissible two-plane. At a branch point it is critical.
\end{enumerate}
\end{theorem}

At a branch point, \eqref{density} quantifies how quickly the zero phase disappears under rescaling. The two graphs may still separate arbitrarily close to the point. The conclusions concern contacts between the phases and do not address one-phase singularities.

\Needspace{5\baselineskip}
\subsection{A perimeter estimate at contact}
Suppose that the two phases of a globally Lipschitz global minimizer meet and that every contact is a branch point. In Section~\ref{reduction} we show that a gradient larger than the corresponding Bernoulli slope would produce an interior two-phase point. Hence
\begin{equation}\label{caps}
                 |\nabla u^\pm|\le\lambda_\pm\qquad\text{a.e.}
\end{equation}
These bounds turn the variational problem into a geometric one. Indeed, the normalized $p$-harmonic flux of each phase has length at most one. Testing minimality by truncation shows that each phase satisfies a one-sided perimeter inequality. For a set $A$ of locally finite perimeter in $D$, write $P(A;W)=|D\chi_A|(W)$. The inequality is
\begin{equation}\label{inward}
     P(A;W)\le P(G;W)\qquad
     \text{if }G\subset A,\quad A\setminus G\Subset W,\quad W\Subset D
\end{equation}
for every open $W$ and every measurable $G$ as indicated. Inclusions and compact changes of measurable sets are understood up to null sets. For open sets we take their ordinary topological closures.

\begin{theorem}[Size of the common boundary]\label{contact}
Let $A,B$ be disjoint open subsets of $D$ of locally finite perimeter, each satisfying \eqref{inward}. Put $K=\cl A\cap\cl B\cap D$. There is a constant $c_n>0$ such that, if $z\in K$ and $\cl{B_R(z)}\subset D$, then
\begin{align}
  \HH^{n-2}(K\cap\partial B_R(z))&\ge c_n R^{n-2},\label{slice}\\
  \HH^{n-1}(K\cap B_R(z))&\ge c_n R^{n-1}.\label{mass}
\end{align}
Here $\HH^0$ denotes counting measure.
\end{theorem}

The difficulty is that \eqref{inward} allows only deletions. To use the strict maximum principle for area-minimizing boundaries, we replace $A$ and $B^c$ inside a ball by perimeter minimizers with the same respective exterior data. We can order these replacements so that their boundaries meet at every original contact inside the ball. They may acquire further contacts. A comparison with half-spaces ensures that their common boundary can reach the sphere only at a contact of the original sets. Stationarity then yields \eqref{slice}, and integration in the radius gives \eqref{mass}.

For $A=C_+$ and $B=C_-$, both phases have positive lower density at every contact by nondegeneracy and local Lipschitz continuity. Thus \eqref{mass} gives a point on both reduced boundaries. There the limiting half-spaces are complementary, so the two free boundaries are regular nearby. Once they are graphs, \eqref{inward} gives a differential inequality for their separation. The strong minimum principle forces the graphs to agree on a disk, producing the required interior two-phase point.

The gradient bounds \eqref{caps}, when imposed locally, give the following rigidity result.

\begin{corollary}[Local rigidity]\label{local}
Let $u$ be a local minimizer in a ball $D$ and suppose that \eqref{caps} holds in $D$. If $z\in\TP$, then for some unit vector $e$,
\[
                 u(x)=H_{\lambda_+,\lambda_-,e}(x-z)
                      \qquad\text{for every }x\in D .
\]
\end{corollary}

\subsection{Organization of the proof}
Section~\ref{flux} relates flux to perimeter and records the compactness and slope properties of minimizers. In Section~\ref{reduction} we prove the gradient bounds \eqref{caps} in the absence of an interior two-phase point. The proof of Theorem~\ref{contact} in Section~\ref{geometry} is purely geometric. Section~\ref{rigid} combines these arguments to prove Corollary~\ref{local} and Theorem~\ref{main}. Section~\ref{bandsec} gives an independent estimate for both phases in equatorial bands. Appendix~\ref{other} proves the global classification a second way, using the improvement of flatness in \cite{BF24} in place of the global classification in \cite{BF26}.

\section{Variations and blow-ups}\label{flux}
We first recall the local estimates for \eqref{energy} that will be used in the proof. A minimizer is locally Lipschitz and $p$-harmonic in each phase. For each sign there is a constant $c=c(n,p,\lambda_+,\lambda_-)>0$ such that
\begin{equation}\label{nd}
         \sup_{B_r(z)}u^\pm\ge c r
  \qquad\text{if }z\in\partial C_\pm,\quad B_r(z)\Subset D .
\end{equation}
These facts follow from \cite[Theorems~1.2 and 2.1, Proposition~2.2]{BF24}. For \eqref{nd}, apply the integral estimate of \cite[Proposition~2.2]{BF24} in a ball of radius $r/2$ centered at a point of $C_\pm\cap B_{r/2}(z)$. The $p$th root of the average of $(u^\pm)^p$ on this ball is bounded by the supremum of $u^\pm$ on $B_r(z)$. Here and below a change of sign interchanges $\lambda_+$ and $\lambda_-$.

At a one-phase point $z\in\partial C_+\setminus\partial C_-$, a smooth function $\psi$ with $\psi(z)=0$, $\nabla\psi(z)\ne0$ and $\psi^+\le u^+$ near $z$ satisfies
\begin{equation}\label{optest}
                       |\nabla\psi(z)|\le\lambda_+
\end{equation}
by \cite[Lemma~3.2(ii)]{BF24}. Indeed, $u^-=0$ in a neighborhood of $z$, so $\psi\le u$ there. If a strict lower test is required, subtract $\ve|x-z|^2$ from $\psi$. This preserves its gradient at $z$. The same argument applies to the negative phase after interchanging the signs and their costs.

At a contact $z\in\TP$ we use the following flatness theorem \cite[Theorem~1.1]{BF24}. Write
\[
                        u_{z,r}(x)=\frac{u(z+rx)}r .
\]
If for some $B_r(z)\Subset D$ and some admissible two-plane $H$ we have
\begin{equation}\label{flatness}
                     \|u_{z,r}-H\|_{L^\infty(B_1)}\le\ve_0 ,
\end{equation}
then, in suitable coordinates near $z$, the two phases are given by
\begin{equation}\label{graphs}
   C_+=\{x_n>f_+(x')\},\qquad C_-=\{x_n<f_-(x')\},\qquad f_-\le f_+ ,
\end{equation}
where $f_\pm$ are $C^{1,\eta}$ for every $0<\eta<1/3$. The threshold $\ve_0>0$ can be chosen uniformly when the positive slope of $H$ ranges over a compact subinterval of $(0,\infty)$. We call a contact \emph{regular} if the two phases admit such a representation.

\subsection{The flux of one phase}
We vary just one phase. The first step gives a lower bound for the divergence of its normalized flux. The gradient bound in \eqref{caps} enters only in the second step, where we compare the phase with an arbitrary subset.

\begin{lemma}[Flux and perimeter]\label{calibration}
Let $u$ be a local minimizer, let $w$ be one of $u^+/\lambda_+$ and $u^-/\lambda_-$, and put $A=\{w>0\}$. Then $A$ has locally finite perimeter, and
\begin{equation}\label{fluxineq}
        |D\chi_A|\le\diver X\quad\text{in distributions},\qquad
        X=|\nabla w|^{p-2}\nabla w .
\end{equation}
Here $X=0$ at zero gradients. If $|\nabla w|\le1$ almost everywhere, then $A$ satisfies \eqref{inward}.
\end{lemma}
\begin{proof}
\proofstep{The truncation}
We work with the positive sign. Fix $B\Subset D$ and $0\le\phi\in C_c^\infty(B)$. For $t>0$ use the competitor
\[
                 \lambda_+(w-t\phi)^+-u^- .
\]
Its positivity set is contained in $A$, and its negative part is unchanged. Subtracting the common negative energy and dividing by $\lambda_+^p$ gives
\begin{equation}\label{trunc}
 \int_{\{0<w\le t\phi\}}\left(|\nabla w|^p+p-1\right)
 \le\int_{\{w>t\phi\}}
        \left(|\nabla w-t\nabla\phi|^p-|\nabla w|^p\right).
\end{equation}
All integrals here are over subsets of $B$. Since $s^p+p-1\ge ps$ for $s\ge0$, division by $pt$ and dominated convergence on the right give
\begin{equation}\label{coarea}
 \limsup_{t\downarrow0}
      \frac1t\int_{\{0<w\le t\phi\}}|\nabla w|
          \le -\int X\cdot\nabla\phi .
\end{equation}
For domination one can use $C_p(|\nabla w|+|\nabla\phi|)^{p-1}|\nabla\phi|$ for $0<t<1$. No lower bound on $|\nabla w|$ is required.

The functions $f_t=\min(w/t,\phi)$ converge in $L^1$ to $\phi\chi_A$. By the Sobolev chain rule,
\[
 \int|\nabla f_t|=
   \frac1t\int_{\{0<w\le t\phi\}}|\nabla w|
             +\int_{\{w>t\phi\}}|\nabla\phi|.
\]
First take $\phi$ equal to one on a smaller ball. Lower semicontinuity and \eqref{coarea} give locally finite perimeter. For a general nonnegative test the two measures in
\[
          D(\phi\chi_A)=\phi D\chi_A+\chi_A\nabla\phi\dd x
\]
are mutually singular. Lower semicontinuity now gives
\[
       \int\phi\dd|D\chi_A|+\int_A|\nabla\phi|
            \le -\int X\cdot\nabla\phi+\int_A|\nabla\phi|.
\]
Cancel the last term. The distributional inequality is local, so a partition of unity gives \eqref{fluxineq} for arbitrary nonnegative tests in $D$. The negative sign follows on interchanging the signs and their costs.

\proofstep{Comparison with a set of finite perimeter}
Under the gradient bound, $|X|\le\chi_A$ almost everywhere. We include the trace argument since the distributional divergence in \eqref{fluxineq} can charge the free boundary. Fix $G\subset A$ as in \eqref{inward} with finite perimeter in $W$. Choose $0\le\zeta\in C_c^\infty(W)$ equal to one on a neighborhood of the compact change. Write $g_\ve=\chi_G*\rho_\ve$, where $\rho_\ve$ is a nonnegative smooth radial mollifier of mass one, supported in $B_\ve$. Testing with $\zeta(1-g_\ve)$ gives
\begin{align}
 \int\zeta(1-g_\ve)\dd|D\chi_A|
 &\le -\int(1-g_\ve)X\cdot\nabla\zeta
                   +\int\zeta X\cdot\nabla g_\ve \notag\\
 &\le o(1)+\int \big((\zeta\chi_A)*\rho_\ve\big)\dd|D\chi_G| .
 \label{pair}
\end{align}
In the first term use dominated convergence, $G=A$ near $\spt\nabla\zeta$ and $X=0$ off $A$. In the second term we used $|\nabla g_\ve|\le |D\chi_G|*\rho_\ve$ on the support of the test, followed by Fubini's theorem and symmetry of the kernel. All convolutions may be taken after extension by zero outside $W$, since the test is supported a positive distance from $\partial W$.

Write $\partial^*E$ for the reduced boundary and $E^{(i)}$ for points of density $i$. The structure theorem for sets of finite perimeter \cite[Chapters~15--16]{Maggi} gives, up to $\HH^{n-1}$-null sets,
\begin{align*}
 \partial^*A&=(\partial^*A\cap G^{(0)})
               \cup(\partial^*A\cap\partial^*G),\\
 \partial^*G&=(\partial^*G\cap A^{(1)})
               \cup(\partial^*A\cap\partial^*G).
\end{align*}
Indeed $G\subset A$, and a set of finite perimeter has density zero or one or a half-space blow-up at $\HH^{n-1}$-almost every point. At a reduced boundary point the convolution of the characteristic function with a radial mollifier tends to $1/2$. At density-zero and density-one points it tends to zero and one, respectively. Since $\zeta$ is continuous, the leftmost and rightmost integrals in \eqref{pair} have the same contribution from $\partial^*A\cap\partial^*G$, namely
\[
           \frac12\int_{\partial^*A\cap\partial^*G}\zeta\dd\HH^{n-1}.
\]
Thus dominated convergence and cancellation give
\[
 \int_{\partial^*A\cap G^{(0)}}\zeta\dd\HH^{n-1}
       \le\int_{\partial^*G\cap A^{(1)}}\zeta\dd\HH^{n-1}.
\]
Adding the full common term to both sides gives
\[
           \int\zeta\dd|D\chi_A|\le\int\zeta\dd|D\chi_G|.
\] The perimeter measures agree where the sets agree locally, and $\zeta=1$ near the change. This proves \eqref{inward}.
\end{proof}

\Needspace{5\baselineskip}
\subsection{Limits and boundary slopes}
A blow-up of $u$ at a free boundary point $z$ is a locally uniform limit of $u_{z,r_j}$ along radii $r_j\downarrow0$. Such limits exist along subsequences by local Lipschitz continuity.

\Needspace{7\baselineskip}
\begin{lemma}[Compactness at fixed exponent]\label{compact}
Let $u_j$ be minimizers on domains exhausting $\R^n$, with a common Lipschitz bound on each fixed ball for all large $j$. If $u_j\to U$ locally uniformly, then $U$ is a global minimizer. If zero is a two-phase point of every $u_j$, it is also a two-phase point of $U$. Every blow-up at zero of a blow-up of $u$ at $z$ is a blow-up of $u$ at $z$.
\end{lemma}
\begin{proof}
Fix concentric balls $B_s\Subset B_{s+\delta}$ with arbitrary center, $0<\delta<1$, and take $v-U\in W^{1,p}_0(B_s)$. Extend $v$ by $U$ outside the ball. In the annulus interpolate between $U$ and $u_j$ by a radial cutoff equal to one on the inner sphere and zero on the outer sphere. Use $v$ inside $B_s$ and $u_j$ outside $B_{s+\delta}$. The gradient in the annulus is bounded by
\[
         C+\delta^{-1}\|U-u_j\|_{L^\infty(B_{s+\delta})},
\]
with $C$ independent of $j$ and $\delta$. The potential is bounded. Keeping $\delta$ fixed while passing to the limit gives
\[
          \limsup_j \J(u_j;B_s)\le \J(v;B_s)+C_s\delta .
\]
The gradient term is weakly lower semicontinuous. Since the potential is lower semicontinuous, including at zero, Fatou's lemma and then $\delta\downarrow0$ give $\J(U;B_s)\le\J(v;B_s)$. The assertion about contacts follows from \eqref{nd} and $U(0)=0$.

For the last assertion suppose $u_{z,r_j}\to V$ and $V_{0,s_k}\to W$ locally uniformly. Choose increasing indices $j_k$ such that
\[
           \|u_{z,r_{j_k}}-V\|_{L^\infty(B_{k s_k})}\le s_k/k .
\]
Then $\|u_{z,r_{j_k}s_k}-V_{0,s_k}\|_{L^\infty(B_k)}\le1/k$. This proves the claim.
\end{proof}

\begin{lemma}[Slopes at a regular boundary]\label{slopes}
If $a x_n^+-b x_n^-$ is a global minimizer with $a,b>0$, then \eqref{law} holds. If only one of $a,b$ is positive and the other is zero, the positive slope equals the Bernoulli value of the corresponding sign.

At a regular contact the blow-up is unique. Its slopes are the inward normal derivatives of the phase magnitudes and satisfy \eqref{law}. If either slope is strictly larger than its Bernoulli value, the two graphs coincide near the contact.
\end{lemma}
\begin{proof}
For the positive phase of a two-plane, the field in Lemma~\ref{calibration} is
\[
       X=\left(\frac{a}{\lambda_+}\right)^{p-1}e_n\chi_{\{x_n>0\}}.
\]
Its divergence is $(a/\lambda_+)^{p-1}$ times surface measure on the plane. Inequality \eqref{fluxineq} gives $a\ge\lambda_+$, and the same argument gives $b\ge\lambda_-$.

To obtain the jump identity, write $V_p$ for the sum of the two phase costs in \eqref{energy}. For any minimizer $v$, differentiation under $x\mapsto x+tY(x)$, $Y\in C_c^1(B;\R^n)$, gives
\begin{equation}\label{stress}
 \int_B \left[
   (|\nabla v|^p+V_p(v))\diver Y
   -p|\nabla v|^{p-2}\nabla v\cdot DY\,\nabla v
                   \right]\dd x=0 .
\end{equation}
The second term in the integrand is zero where $\nabla v=0$. To obtain \eqref{stress}, use the competitor $v\circ(\mathrm{Id}+tY)^{-1}$ and change variables before differentiating. The phase indicators then remain fixed. On each half-space the tensor in \eqref{stress} for a two-plane is constant. Its normal component on the plane, computed against the same normal on both sides, has scalar coefficients
\[
             (p-1)(\lambda_+^p-a^p),\qquad
             (p-1)(\lambda_-^p-b^p).
\]
Testing with arbitrary $Y$ gives equality of the two coefficients, which proves \eqref{law}. For a one-phase plane the tensor on the zero side is zero, so the coefficient on the nonzero side vanishes.

Now suppose \eqref{graphs} holds at $z$. The difference $f_+-f_-$ has a minimum at $z'$, so the tangent planes agree. Each phase magnitude has a continuous gradient up to its own graph by boundary regularity for the $p$-Laplacian with zero Dirichlet data \cite{Lieberman}. Its tangential derivatives vanish, and its inward derivative is positive by \eqref{nd}. First-order expansion on the two sides, with extension by zero outside each phase, gives a unique two-plane limit. In fact, the rescaled graphs converge to the tangent plane, and in the shrinking strip between the graphs and that plane the error is bounded by the Lipschitz constant times the strip width. By Lemma~\ref{compact} the limit is a minimizer.

At a one-phase point of either graph the other sign vanishes in a neighborhood. The same argument gives a one-phase plane and hence the corresponding Bernoulli slope. If, for example, the positive slope at $z$ exceeds $\lambda_+$, continuity of the positive boundary gradient excludes positive one-phase points nearby. A strict gap between the graphs would give such a point on the upper graph. The graphs therefore agree near $z$. The other sign is identical.
\end{proof}

\section{The critical gradient bounds}\label{reduction}
Suppose that the gradient in one phase exceeds its Bernoulli value. Rescaling near points of almost maximal gradient produces a limit with an affine phase. We need an interior two-phase point of the original minimizer. To pass from the limit back to the minimizer, we first show how a supporting half-space for one phase of a blow-up implies regularity at the original point.

\subsection{Blow-ups supported in a half-space}
We use the boundary expansion of Danielli, Petrosyan and Shahgholian \cite[Lemma~A.1]{DPS}, in the form for a phase supported in a half-space. See also Fotouhi and Shahgholian \cite[Lemma~B.1(i)]{FS}. We give the comparison argument to specify where uniform ellipticity is needed.

\begin{lemma}[Expansion in a supporting half-space]\label{support}
Suppose $f\ge0$ is Lipschitz in $B_1$, $p$-harmonic wherever it is positive, and vanishes on $\{x_n\le0\}\cap B_1$. If $\sup_{B_r} f\ge c r$ for all small $r$, then for some $\alpha\ge c$,
\[
                     \frac{f(rx)}r\longrightarrow\alpha x_n^+
                 \qquad\text{locally uniformly as } r\downarrow0 .
\]
\end{lemma}
\begin{proof}
Write $H=\{x_n>0\}$ and
\[
             L(r)=\sup_{H\cap B_r}\frac{f(x)}{x_n}.
\]
Projection onto the plane gives $L(r)\le\Lip(f)$, and $L(r)$ decreases to some $\alpha\ge c$ as $r\downarrow0$. Along an arbitrary sequence $r_j\downarrow0$, pass to a subsequence with locally uniform limit $F$ of $f_j(x)=f(r_jx)/r_j$. Then $0\le F\le\alpha x_n^+$. Suppose $F(q)<\alpha q_n$ at some $q\in H$. Choose $R>4|q|$ and a closed ball $S\subset H\cap B_{R/4}$ about $q$ on which $F/x_n$ is bounded above by a constant strictly smaller than $\alpha$. Since $L(Rr_j)\to\alpha$, for some fixed $0<\delta<1$ and all large $j$,
\[
        g_j:=\frac{f_j}{L(Rr_j)}\le (1-\delta)x_n\ \text{on } S,
               \qquad g_j\le x_n\ \text{in }H\cap B_R.
\]
Let $h$ solve the $p$-Dirichlet problem in $(H\cap B_R)\setminus S$ with boundary values $(1-\delta)x_n$ on $\partial S$ and $x_n$ elsewhere. The solution is continuous up to the boundary by the exterior cone condition. By comparison,
\[
                  0\le g_j\le h\le x_n
                  \qquad\text{in }(H\cap B_R)\setminus S.
\]
For the middle inequality, compare on $\{g_j>h+\ve\}$, compactly contained in the domain and in the positivity set of $g_j$, then let $\ve\downarrow0$.

In the interior $h<x_n$. Indeed, at a point of equality $\nabla h=e_n$, so near it the difference solves a uniformly elliptic linear equation. Its zero set would be open as well as closed in the connected domain, contradicting the inner boundary values. More explicitly, writing $\mathcal A(\xi)=|\xi|^{p-2}\xi$, the coefficient matrix of the difference is
\[
          \int_0^1 D\mathcal A\big((1-t)\nabla h+t e_n\big)\dd t .
\]
The entire segment stays away from zero in a sufficiently small neighborhood of a point of equality. This applies also when $1<p<2$.

Near the flat boundary in $B_{R/2}$ the odd reflection of $h$ is $p$-harmonic, as follows by testing in the upper half with the difference of a test function and its reflection. Hence $h$ is $C^1$ up to the plane. There $\partial_n h\le1$, and equality would give $\nabla h=e_n$. In such a neighborhood the reflected solution is smooth and the preceding matrix is smooth and uniformly elliptic. The linear Hopf lemma for $x_n-h$ would give $\partial_n h<1$, a contradiction.

Thus $h/x_n$ extends continuously to the flat boundary with values $\partial_n h<1$. Extend the quotient to $S$ by $1-\delta$. Its maximum on $\cl H\cap\cl{B_{R/2}}$ is at most $1-\gamma$ for some $\gamma>0$. It follows that
\[
                  L(Rr_j/2)\le(1-\gamma)L(Rr_j),
\]
contrary to $\alpha>0$. This identifies every subsequential limit.
\end{proof}

\begin{figure}[htbp]
\centering
\begin{tikzpicture}[x=1cm,y=1cm,>=Latex,every node/.style={font=\small}]
 \foreach \i in {0,4.7,9.4}{
   \begin{scope}[shift={(\i,0)}]
   \begin{scope}
    \clip (0,0) circle (1.45);
    \ifdim\i pt>1pt
      \fill[negative] (-1.5,0) rectangle (1.5,-1.5);
    \fi
    \ifdim\i pt>6pt
      \fill[positive] (-1.5,0) rectangle (1.5,1.5);
    \fi
   \end{scope}
   \draw[bound,semithick] (0,0) circle (1.45);
   \ifdim\i pt<1pt
       \draw[bound,dashed] (-1.45,0)--(1.45,0);
   \else
       \draw[bound,thick] (-1.45,0)--(1.45,0);
   \fi
   \fill[ink] (0,0) circle (1.6pt);
   \end{scope}
 }
 \draw[->,semithick,ink] (1.68,0) -- (3.02,0);
 \draw[->,semithick,ink] (6.38,0) -- (7.72,0);
 \node at (0,.58) {$V^-=0$};
 \node at (4.7,.58) {$W^-=0$};
 \node at (4.7,-.56) {$W^-=-b x_n$};
 \node at (9.4,.58) {$H^+=a x_n$};
 \node at (9.4,-.56) {$H^-=-b x_n$};
 \node[font=\footnotesize] at (0,-1.82) {Support condition};
 \node[font=\footnotesize] at (4.7,-1.82) {One linear phase};
 \node[font=\footnotesize] at (9.4,-1.82) {Two-plane};
\end{tikzpicture}
\caption{Successive blow-ups at the origin in Proposition~\ref{transfer}. Shading indicates a phase whose profile is known. The white regions carry no information beyond the displayed conditions. Each new limit is also a blow-up of the original minimizer.}\label{tangentfig}
\end{figure}
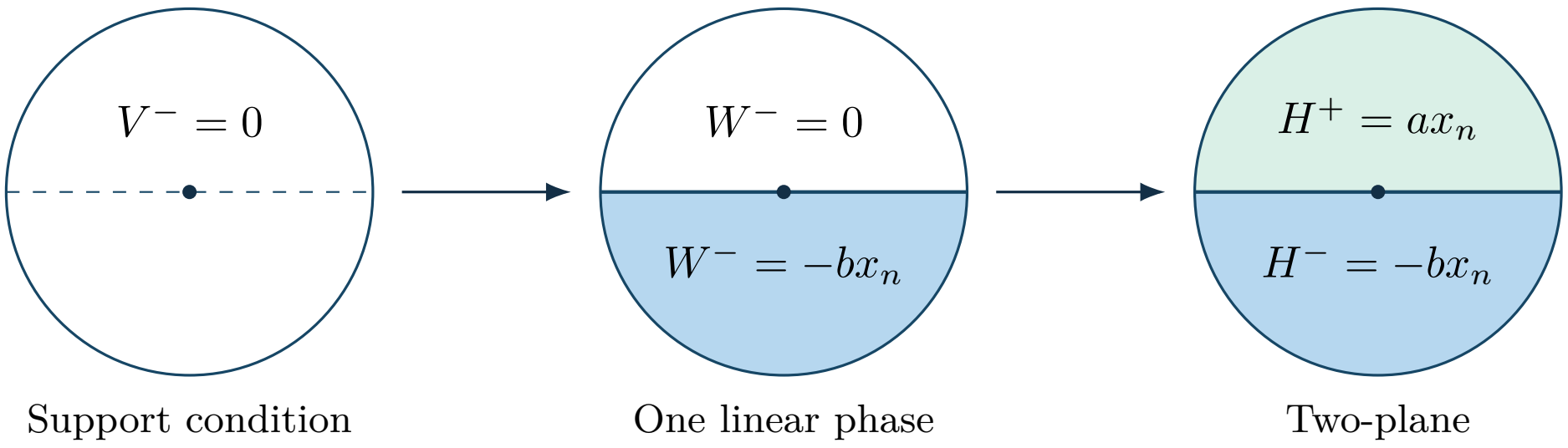

Two successive applications of Lemma~\ref{support} suffice, one for each sign. The order matters. Once the first phase fills a half-space in the limit, the other phase is confined to the opposite half-space. Figure~\ref{tangentfig} shows the two steps.

\begin{proposition}[A half-space criterion]\label{transfer}
Suppose $z\in\TP$ and some blow-up $V$ of $u$ at $z$ has one of its phases contained in a closed half-space through zero. Then $z$ is regular.
\end{proposition}
\begin{proof}
After a rotation and possibly interchanging signs, suppose $V^-=0$ in $\{x_n\ge0\}$. By Lemma~\ref{compact}, $V$ is a global minimizer with two-phase contact at zero. Apply Lemma~\ref{support} to $V^-$ after reflection, using \eqref{nd}. Every blow-up $W$ of $V$ at zero satisfies
\[
                            W^-=b x_n^-,\qquad b>0.
\]
Thus $W^+=0$ on $\{x_n\le0\}$. The same two lemmas give a further blow-up of the form
\[
                         a x_n^+-b x_n^-,\qquad a>0 ,
\]
since the negative part is already homogeneous. This two-plane is a minimizer and satisfies \eqref{law} by Lemma~\ref{slopes}. By two applications of Lemma~\ref{compact}, this plane is a blow-up of $u$ at $z$. We can therefore apply \eqref{flatness} at a sufficiently small scale.
\end{proof}

\begin{lemma}[A lower test with large slope]\label{test}
Let $z\in\partial C_+$. Suppose a smooth function $\psi$ satisfies
\[
     \psi(z)=0,\qquad \psi^+\le u^+\ \text{near }z,\qquad
                  |\nabla\psi(z)|>\lambda_+ .
\]
Then $z$ is a regular interior two-phase point. The inward slope of the positive phase at $z$ is at least $|\nabla\psi(z)|$. The analogous statement holds for the other sign.
\end{lemma}
\begin{proof}
By \eqref{optest}, $z\in\TP$. Rotate coordinates so that $\nabla\psi(z)=c e_n$, with $c>\lambda_+$. Every blow-up $V$ at $z$ satisfies
\[
                     V^+\ge c x_n^+,\qquad
                     V^-=0\quad\text{on }\{x_n\ge0\}.
\]
Proposition~\ref{transfer} gives regularity. Evaluating the positive part of the tangent two-plane at $e_n$ shows that its slope is at least $c$. Lemma~\ref{slopes} now gives coincidence of the graphs in a neighborhood of $z$.
\end{proof}

\subsection{Approximating the largest phase gradient}
The next argument uses the rescaling at a sequence of large gradients from \cite[Lemma~4.1]{BF26}. A quadratic test transfers the information from the limiting affine component to free boundary points of the original minimizer.

\begin{proposition}\label{grad}
Let $u$ be a globally Lipschitz global minimizer with $\TP\ne\varnothing$. If
\[
                     a=\sup_{C_+}|\nabla u|>\lambda_+ ,
\]
then there are regular interior two-phase points at which the positive inward slopes tend to $a$. The same holds for the negative sign. In particular, if there is no interior two-phase point, then \eqref{caps} holds throughout $\R^n$.
\end{proposition}
\begin{proof}
Choose $x_j\in C_+$ with $|\nabla u(x_j)|\to a$, and define
\[
 d_j=\dist(x_j,\partial C_+),\qquad
                    v_j(x)=\frac{u(x_j+d_jx)}{d_j}.
\]
The distances are positive and finite. Each $v_j$ is a global minimizer, is positive on $B_1$ and vanishes at some $\xi_j\in\partial B_1$. Thus the $v_j$ are locally uniformly bounded with a common Lipschitz constant. Pass to a locally uniform limit $V$ with $\xi_j\to\xi$. Interior $C^{1,\beta}$ estimates for $p$-harmonic functions yield
\[
                    V\ge0\ \text{in }B_1,\qquad
                    \nabla V(0)=a e,\quad |e|=1,\qquad V(\xi)=0 .
\]
Since $\nabla V(0)\ne0$, the nonnegative $p$-harmonic limit is nonconstant. The strong minimum principle gives $V>0$ in $B_1$.

\proofstep{The limiting positive component}
On the component $\Omega$ of $\{V>0\}$ containing $B_1$, interior convergence gives $\lap V=0$ and $|\nabla V|\le a$. The nonnegative function $a-\partial_e V$ vanishes at zero. At each of its zeros the bound $|\nabla V|\le a$ gives $\nabla V=a e$. In a neighborhood of such a point $V$ is smooth and differentiation of its equation gives
\[
          \diver\big(D\mathcal A(\nabla V)\nabla(a-\partial_e V)\big)=0,
                 \qquad \mathcal A(q)=|q|^{p-2}q .
\]
The matrix is uniformly elliptic in that neighborhood. The strong minimum principle makes the zero set relatively open in $\Omega$, and it is also relatively closed. Hence $\nabla V=a e$ on $\Omega$. This component is the entire positive half-space of the resulting affine function. Indeed its boundary lies in the zero plane of that function, so it is both open and relatively closed in the positive half-space. The point $\xi$ lies on the plane.

\proofstep{A quadratic test on the rescaled minimizers}
Apply a fixed rigid motion to the sequence and its limit so that $\xi=0$ and $V=a x_n$ on $\{x_n>0\}$. Fix any $c\in(\lambda_+,a)$ and take
\[
       \beta>\frac{n-1}{p-1},\qquad
       q(x)=c\left(x_n+\beta x_n^2-|x'|^2\right).
\]
Since $\lap q(0)=2c^{p-1}((p-1)\beta-(n-1))>0$, there is $\rho>0$ such that in $\cl{B_\rho}$,
\[
       |\nabla q|>\lambda_+,\qquad \lap q>0,\qquad
       q(x)< V^+(x)\quad(x\ne0).
\]
For the last inequality take $\beta\rho<1$ and $c(1+\beta\rho)<a$. This comparison uses only $V^+\ge0$ on the lower side.

Let $m_j$ be the minimum of $v_j^+-q$ on $\cl{B_\rho}$ and $y_j$ a minimizing point. The limiting difference has a unique minimum at zero. Uniform convergence on $\cl{B_\rho}$ gives $m_j\to0$ and $y_j\to0$, and $y_j$ is interior for all large $j$. If $v_j^+(y_j)>0$, then $q+m_j$ touches a $p$-harmonic function from below there, contrary to $\lap q>0$. Consequently $v_j^+(y_j)=0$ and
\[
                  q(y_j)+m_j=0,\qquad (q+m_j)^+\le v_j^+
                        \quad\text{near }y_j .
\]
The nonzero gradient implies $y_j\in\partial\{v_j>0\}$. By Lemma~\ref{test} this is a regular interior two-phase point. Its positive slope is bounded below by $|\nabla q(y_j)|$, which tends to $c$. The rigid motions and rescalings preserve slopes and the interior contact property. Take $c_k\uparrow a$ and for each $k$ choose a point with positive slope greater than $c_k-1/k$. By continuity from the phase, each of these slopes is at most $a$. This gives the asserted sequence for $u$. Applying the argument to $-u$ with exchanged costs gives the other sign. Finally $\nabla u^\pm=0$ almost everywhere off $C_\pm$.
\end{proof}

\section{Two ordered perimeter minimizers}\label{geometry}
We now prove Theorem~\ref{contact}. The sets $A$ and $B$ admit only the comparison \eqref{inward}. To obtain two sets to which the strict maximum principle applies, we use the order $A\subset B^c$ and minimize perimeter separately with these exterior data. The main tool is the lattice inequality
\begin{equation}\label{lattice}
     P(E\cap F;W)+P(E\cup F;W)\le P(E;W)+P(F;W).
\end{equation}
We also use the compactness and structure theorems for sets of finite perimeter \cite{Maggi}. For a local perimeter minimizer we take the representative of points of density one. By the perimeter density estimates its boundary in the region of minimality is the support of the perimeter measure. This convention preserves the order of the sets.

\begin{lemma}[Perimeter replacements]\label{replace}
Let $A,B$ satisfy the hypotheses of Theorem~\ref{contact}. Let $Q=B_R(z)$ and $\cl Q\subset W\Subset D$, with $W$ open. There are sets $E,F$ in $W$ such that, with inclusions and complements taken in $W$,
\begin{equation}\label{order}
 A\subset E\subset F\subset B^c,\qquad
 E=A,\quad F=B^c\quad\text{a.e. in }W\setminus\cl Q.
\end{equation}
Each minimizes $P(\,\cdot\,;W)$ among all sets with its respective exterior values on $W\setminus\cl Q$. In particular both minimize perimeter locally in $Q$.
\end{lemma}
\begin{proof}
Minimize in the two classes separately. The original sets $A,B^c$ have finite perimeter in $W$ and supply competitors. Compactness in $BV_{\rm loc}(W)$ and lower semicontinuity give minimizers in both classes. Perimeter is counted on all of $W$, including any jump on $\partial Q$. There is no prescribed trace from inside $Q$.

If $S$ denotes either minimizer, then $S$ contains $A$ and avoids $B$ outside $\cl Q$. Thus $A\setminus S$ and $B\cap S$ are compactly contained in $W$ up to null sets. By \eqref{lattice} and \eqref{inward} for $A$,
\[
 P(S\cup A;W)\le P(S;W)+P(A;W)-P(S\cap A;W)
                      \le P(S;W).
\]
Thus adjoining $A$ preserves minimality. Similarly, \eqref{inward} for $B$ gives
\[
 P(S\cup B^c;W)=P(B\setminus S;W)\ge P(B;W)=P(B^c;W).
\]
Applying \eqref{lattice} to $S,B^c$ gives $P(S\cap B^c;W)\le P(S;W)$. Perform both operations on each minimizer. Since $A$ and $B$ are disjoint, the resulting minimizers lie between $A$ and $B^c$. Take their intersection for $E$ and their union for $F$. The exterior values are ordered, so the two new sets are admissible in their respective classes. The sum of the two perimeters cannot increase by \eqref{lattice}, and neither can fall below its minimum. This proves \eqref{order}.
\end{proof}

Set
\[
      M_E=Q\cap\spt |D\chi_E|,\qquad
      M_F=Q\cap\spt |D\chi_F|,\qquad
      M=M_E\cap M_F .
\]
If $x\in K\cap Q$, then every ball centered at $x$ and contained in $Q$ meets both open sets in positive volume. By \eqref{order} neither characteristic function is constant there, so the relative isoperimetric inequality gives positive perimeter for both. Hence
\begin{equation}\label{KinM}
                           K\cap Q\subset M .
\end{equation}

\begin{figure}[htbp]
\centering
\begin{tikzpicture}[x=1cm,y=1cm,>=Latex,
 txt/.style={font=\small},lab/.style={font=\footnotesize,align=center}]
\begin{scope}
 \fill[blueedge!6] (0,0) circle (1.62);
 \draw[blueedge,thick] (0,0) circle(1.62);
 \draw[blueedge!80!black,line width=1.5pt] (-1.62,0)--(1.62,0);
 \draw[blueedge,dashed] (0,0) circle (.81);
 \fill[edgeink] (-1.62,0) circle(2pt) (1.62,0) circle(2pt);
 \fill[black] (0,0) circle(1.3pt);
 \node[txt,below left] at (0,0) {$z$};
 \node[txt] at (0,.43) {$A$};
 \node[txt] at (0,-.48) {$B$};
 \node[txt] at (0,1.22) {$Q$};
 \draw[->,thin] (2,.76)--(1.62,.08);
 \node[lab,above] at (2,.76) {$K\cap\partial Q$};
 \node[lab,below] at (0,-1.84) {Flat contact, $K\cap Q=M$};
\end{scope}
\begin{scope}[shift={(7.15,0)}]
 \fill[blueedge!6] (0,0) circle(1.62);
 \begin{scope}\clip (0,0) circle(1.62);
 \fill[rem] (1.37,-2) rectangle (2,2);
 \end{scope}
 \draw[blueedge,thick] (0,0) circle(1.62);
 \draw[dashed,edgeink] (1.62,0) circle(1.12);
 \draw[edgeink,thick] (1.37,-1.34)--(1.37,1.34);
 \draw[thin] (0,0)--(1.62,0);
 \fill[black] (0,0) circle(1.3pt) (1.62,0) circle(1.3pt);
 \node[txt,below left] at (0,0) {$z$};
 \node[txt,right] at (1.62,0) {$y$};
 \node[txt] at (2.27,.55) {$U$};
 \node[txt] at (-.52,.68) {$H$};
 \node[txt,above] at (1.37,1.35) {$\partial H$};
 \node[lab,below] at (.43,-1.84) {The cap $\cl Q\setminus H$ lies in $U$};
\end{scope}
\end{tikzpicture}
\caption{A planar section of the comparison ball. On the left the marked points belong to $K\cap\partial Q$ and the dashed circle bounds $B_{R/2}(z)$. On the right $y\notin\cl A$ and the shaded cap is contained in $U$.}\label{capfig}
\end{figure}
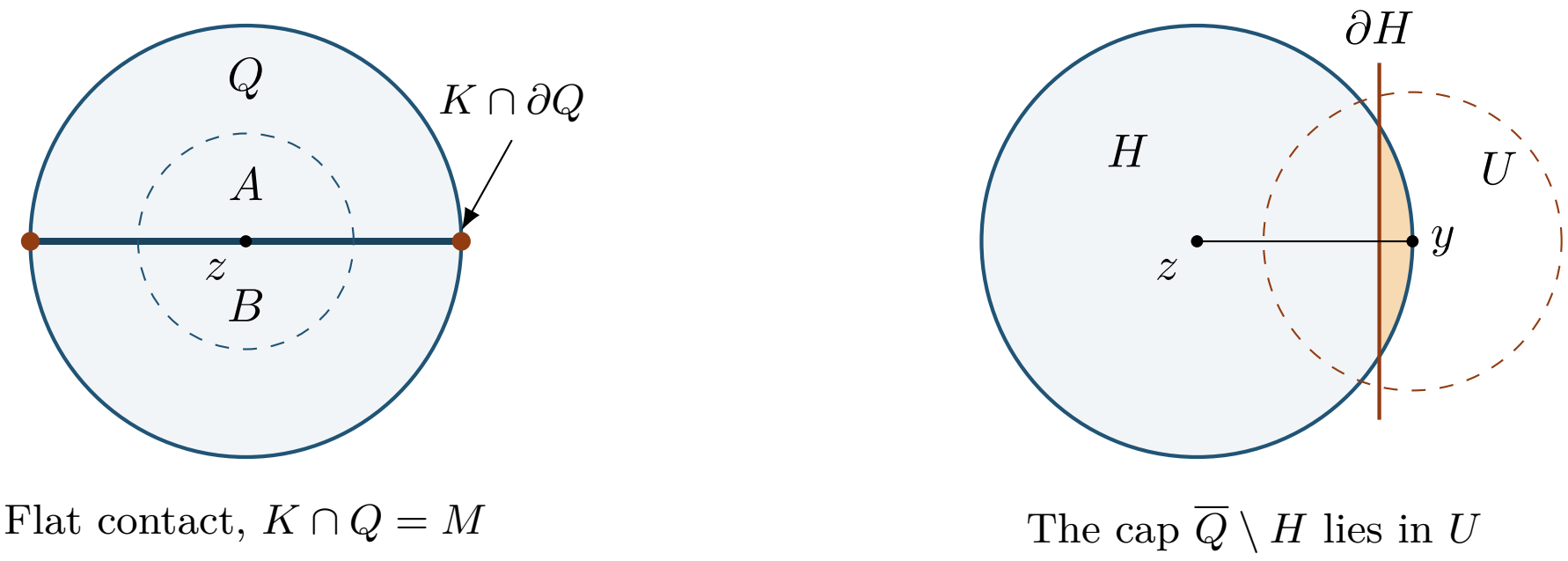

Inside $Q$ we need only \eqref{KinM}. On the sphere, however, every limit point of $M$ must belong to $K$. The exterior values and the strict convexity of $Q$ give this control (Figure~\ref{capfig}).

\begin{lemma}[Control at the sphere]\label{edge}
The common boundary of the replacements satisfies
\begin{equation}\label{reach}
                   \cl M\cap\partial Q\subset K\cap\partial Q .
\end{equation}
For $y\in\partial Q$ and $0<s<R/2$ one has
\begin{equation}\label{upper}
          P(E;Q\cap B_s(y))+P(F;Q\cap B_s(y))
                    \le C_n s^{n-1}.
\end{equation}
\end{lemma}
\begin{proof}
\proofstep{A cap with constant exterior values}
Suppose $y\in\partial Q\setminus\cl A$. Choose a small ball $U\Subset W$ about $y$ with $U\cap A=\varnothing$. Let $e=(y-z)/R$. For sufficiently small $\delta>0$ the half-space
\[
                H=\{x:(x-z)\cdot e<R-\delta\}
\]
satisfies $\cl Q\setminus H\Subset U$. This uses the strict convexity of $Q$. In $U$ replace $E$ by $E\cap H$. The change is confined to the closed cap and preserves the exterior data because $E$ is empty outside $\cl Q$ in $U$. By minimality and \eqref{lattice},
\[
         P(E;U)\le P(E\cap H;U),\qquad
         P(E\cup H;U)\le P(H;U).
\]
Inside $U$ the union $E\cup H$ agrees with $H$ off the closed cap. Extend this union by $H$ on the complement of $U$. This gives a compact perturbation of a half-space, for which equality of perimeters in $U$ forces equality of the sets up to null sets. Indeed the constant vector $-e$ pairs with $D\chi_H$ to give $|D\chi_H|$. Writing $S$ for the extended union, the compact support of $\chi_S-\chi_H$ in $U$ gives
\[
   P(H;U)=\int_U(-e)\cdot\mathrm{d}D\chi_H
      =\int_U(-e)\cdot\mathrm{d}D\chi_S\le P(S;U)\le P(H;U).
\]
Thus $D\chi_S=-e\,|D\chi_S|$ in $U$. All tangential derivatives of $\chi_S$ therefore vanish. The difference of the two characteristic functions extends by zero to a compactly supported function with zero tangential derivatives, and must vanish since $n\ge2$.

Thus $E\subset H$ in $U$, and $M_E$ stays away from $y$. If $y\notin\cl B$, apply the same proof to $F^c$, which minimizes with exterior data $B$. This proves \eqref{reach}.

\proofstep{The area near the cap}
For $T=Q\cap B_s(y)$, deleting $T$ from $E$ preserves its exterior values. Apply \eqref{lattice} to $E$ and $T^c$ and use minimality to obtain
\[
 P(E;T)\le P(E\cup T^c;W)
          \le P(E;W)+P(T;W)-P(E\setminus T;W)
          \le P(T;W).
\]
The sphere of radius $s$ and the cap of $\partial Q$ inside $B_s(y)$ have total area at most $C_n s^{n-1}$, by projection onto the tangent plane for the latter. The same proof applies to $F$.
\end{proof}

\Needspace{6\baselineskip}
\begin{proof}[Proof of Theorem~\ref{contact}]
\proofstep{Stationarity on the common boundary}
By the strict maximum principle of Simon \cite{Simon}, in the form stated by Ziemer and Zumbrun \cite[Theorem~3.1]{ZZ}, the boundaries of nested perimeter minimizers agree near each interior point of contact, including a singular point. This is the comparison used for level sets of functions of least gradient in \cite{SWZ}. The weighted version in \cite[Theorem~3.1]{Zuniga} gives the same conclusion for constant weight.

We apply the principle to $E,F$ of Lemma~\ref{replace}. Both minimize against \emph{all} compact changes in $Q$. Thus we need no compactness assumption on the contact set in $Q$, which could accumulate at the sphere. Such an assumption enters the one-sided comparison in \cite[Section~3]{ZZ}.

It follows that $M$ is relatively open and relatively closed in $M_E$. For Borel sets $S\subset\R^n$ define
\[
                 \mu(S)=|D\chi_E|(S\cap M).
\]
This measure is extended by zero off $Q$. Its support relative to $Q$ is $M$, since each point of $M$ has a neighborhood in $Q$ where $M$ agrees with $M_E$. For $Y\in C_c^1(Q;\R^n)$, let $\Phi_t$ be its flow. The area formula gives
\[
  0=\left.\frac{\mathrm d}{\mathrm dt}\right|_{t=0}P(\Phi_t(E);Q)
    =\int_{M_E}\diver_{T_x}Y\dd|D\chi_E|(x),
\]
where the first equality follows from minimality and $T_x$ is the approximate tangent plane. In a neighborhood of each point of $M$ the measure $\mu$ agrees with $|D\chi_E|$. Near every point of $Q\setminus M$ it vanishes. A partition of unity gives
\begin{equation}\label{station}
          \int_M\diver_{T_x}Y\dd\mu(x)=0
                      \qquad(Y\in C_c^1(Q;\R^n)).
\end{equation}
No smoothness of the common boundary was used in this localization.

By \eqref{KinM}, $z\in M$. Monotonicity of area for stationary hypersurfaces gives
\begin{equation}\label{lower}
                         \mu(B_{R/2}(z))\ge c_n R^{n-1}.
\end{equation}
Indeed, choose a point $a$ of $(n-1)$-dimensional density one for $\mu$ in $B_{R/8}(z)$, which is possible since this ball has positive $\mu$-measure and $\mu$ has multiplicity one on a rectifiable set. Apply monotonicity at that point with radius $R/4$. The monotonicity used here follows by inserting $Y(x)=\psi(|x-a|)(x-a)$ in \eqref{station}. For nonincreasing $\psi\ge0$, the identity and $|\operatorname{proj}_{T_x}(x-a)|\le |x-a|$ give
\[
        \int\left((n-1)\psi(|x-a|)+|x-a|\psi'(|x-a|)\right)\dd\mu\le0 .
\]
Take $\psi(r)=\phi(r/s)$ with $\phi$ smooth, nonincreasing, equal to one near zero and supported in $[0,1)$. The last inequality gives
\[
         \frac{\mathrm d}{\mathrm ds}
          \left(s^{1-n}\int\phi\left(\frac{|x-a|}{s}\right)\dd\mu(x)\right)
             \ge0
           \qquad (0<s<\dist(a,\partial Q)).
\]
Approximation of $\chi_{[0,1)}$ from below gives monotonicity of $\mu(B_s(a))/s^{n-1}$.

\proofstep{The estimate on the sphere}
Cover $K\cap\partial Q$ by finitely many balls $B_{s_i}(y_i)$ with centers on this set and $s_i<R/8$. Let $0\le\eta\le1$ vanish on these balls and equal one outside their doubles, with
\[
              |\nabla\eta|\le C\sum_i s_i^{-1}\ind_{B_{2s_i}(y_i)}.
\]
A product of smooth cutoffs has this property. If the set is empty use $\eta=1$. By \eqref{reach}, every point of $\cl M$ on $\partial Q$ lies in an open ball on which $\eta$ vanishes. Hence $\cl M\cap\spt\eta\Subset Q$. Choose $\zeta\in C_c^\infty(Q)$ equal to one near this compact set. On $M$ the field $\zeta(x)\eta(x)(x-z)$ and its first derivatives agree with those of $\eta(x)(x-z)$. We can therefore use the latter field in \eqref{station}. Since $\eta=1$ on $B_{R/2}(z)$, \eqref{upper} and \eqref{lower} give
\begin{align*}
 c_n R^{n-1}
  &\le(n-1)\int\eta\dd\mu
    =-\int_M \nabla_{T_x}\eta\cdot(x-z)\dd\mu(x)\\
  &\le C R\sum_i s_i^{-1}\mu(B_{2s_i}(y_i))
    \le C_n R\sum_i s_i^{n-2}.
\end{align*}
In particular the slice is nonempty. For any countable cover by open balls of radii less than $R/16$, discard balls missing the slice, recenter the others on it and double their radii. A finite subcover exists by compactness, so the preceding lower bound for $\sum_i s_i^{n-2}$ holds up to a dimensional factor for the original cover. Taking the infimum and then letting the maximal radius tend to zero gives \eqref{slice}. When $n=2$ the sum simply counts the balls.

\proofstep{From spheres to a ball}
Cover $K\cap B_R(z)$ by balls $B_{r_i}(x_i)$ with $r_i<R/100$. For $R/2<s<3R/4$ those balls meeting $\partial B_s(z)$ cover the corresponding slice. By the preceding estimate, after recentering on the slice and doubling radii,
\[
       c_n R^{n-2}\le
       \sum_{\{i:\,\lvert |x_i-z|-s\rvert\le r_i\}} r_i^{n-2}.
\]
Each summand occurs on an interval of length at most $2r_i$. Integration gives $c_n R^{n-1}\le\sum_i r_i^{n-1}$, which proves \eqref{mass}.
\end{proof}

\section{Rigidity and two-phase regularity}\label{rigid}
Theorem~\ref{contact} provides a point at which the two phases have complementary half-space limits in measure. One such point suffices. We first obtain a common smooth patch, then use it in two ways. For global classification it supplies an interior two-phase point. For local rigidity we compare each normalized phase with distance to the patch.

\Needspace{7\baselineskip}
\begin{lemma}[Coincidence on a patch]\label{patch}
Let $u$ be a local minimizer satisfying \eqref{caps} in $D$. Every ball compactly contained in $D$ and centered at a point of $\TP$ contains a smaller ball in which the two phases are separated by a single smooth minimal graph.
\end{lemma}
\begin{proof}
\proofstep{Finding a regular point}
Apply Lemma~\ref{calibration} to each sign and Theorem~\ref{contact} to $A=C_+$, $B=C_-$. Here $K=\TP$. In the given ball $K$ has positive $\HH^{n-1}$-measure. At every point of $K$ each phase has positive lower volume density. Indeed, let $L$ be a local Lipschitz bound and take $c\le L$ in \eqref{nd}. In $B_{r/2}$ about a contact one can find, for each sign, a point where the corresponding phase magnitude exceeds $cr/4$. The ball of radius $cr/(8L)$ about that point lies in the same phase inside $B_r$. The presence of the other phase also rules out density one.

The structure theorem for sets of finite perimeter therefore puts $\HH^{n-1}$-almost every point of $K$ in $\partial^* C_+\cap\partial^* C_-$. Choose such a point $y$ in the given ball. Each phase has density $1/2$ at $y$, so the zero phase has density zero there. Regularity at $y$ follows from \cite[Theorem~1.2]{BF26}. It also follows directly from Proposition~\ref{transfer}, as we now show. Since $y$ belongs to both reduced boundaries, the rescaled phase indicators converge in $L^1_{\rm loc}$ to the indicators of half-spaces through zero. The half-spaces are disjoint up to measure zero, hence complementary. If a locally uniform blow-up had the wrong strict sign at an interior point of either half-space, it would have that sign on a ball, contradicting the convergence of the indicators. Proposition~\ref{transfer} therefore gives regularity at $y$. In a cylinder centered at $y$ we have
\[
  C_+=\{x_n>f_+(x')\},\qquad C_-=\{x_n<f_-(x')\},
  \qquad f_-\le f_+,\qquad f_-(y')=f_+(y').
\]

\proofstep{The two graphs agree}
Take a nonnegative smooth test $\phi$ compactly supported in the base disk. For small $t>0$ the changes $f_+\mapsto f_++t\phi$ and $f_-\mapsto f_--t\phi$ each remove part of the corresponding phase. Apply \eqref{inward} separately and differentiate the graph areas at $t=0$ from the right. With
\[
                         T(q)=\frac{q}{\sqrt{1+|q|^2}},
\]
we obtain
\[
        \int T(\nabla f_+)\cdot\nabla\phi\ge0,\qquad
        \int T(\nabla f_-)\cdot\nabla\phi\le0 .
\]
Thus $g=f_+-f_-\ge0$ satisfies
\[
 \int A\nabla g\cdot\nabla\phi\ge0,\qquad
 A=\int_0^1 DT\big(\nabla f_-+s\nabla g\big)\dd s .
\]
The eigenvalues of $DT(q)$ lie between $(1+|q|^2)^{-3/2}$ and $1$. The matrix $A$ is uniformly elliptic on a smaller disk. On a disk $B'_{2s}(y')$ compactly contained in this smaller disk, the weak Harnack inequality gives, for some $q>0$,
\[
  \left(\frac{1}{|B'_s|}\int_{B'_s(y')}g^q\right)^{1/q}
       \le C\inf_{B'_s(y')}g=0.
\]
Here we used continuity and $g(y')=0$. Thus $g$ vanishes near $y'$. For $n=2$ this also follows directly by integrating the one-dimensional divergence inequality. The common graph satisfies both variational inequalities, hence the minimal surface equation. Standard interior elliptic regularity makes it smooth. In particular $y$ is an interior two-phase point.
\end{proof}

\begin{proof}[Proof of Corollary~\ref{local}]
Let $D$ be the ball in the statement. On a smaller patch of the graph from Lemma~\ref{patch}, take one sign and write $w=u^\pm/\lambda_\pm$. Let $\nu$ denote the inward normal to this phase. By Lemma~\ref{slopes}, $\partial_\nu w\ge1$ everywhere on the patch. The gradient bound and continuity up to the graph give the reverse inequality.

Let $d$ be the signed distance to the smooth graph, positive on the side of $w$. In a sufficiently small collar on this side we have
\[
                0<w\le d,\qquad |\nabla d|=1,\qquad
                \nabla w=\nabla d\quad\text{on the graph}.
\]
The bound follows by integration along a normal segment. Write $\kappa_i$ for the eigenvalues of the tangential derivative of $\nu$ at the foot of this segment. The map $y\mapsto y+d\nu(y)$ has tangential factors $1+d\kappa_i$. Since $\sum_i\kappa_i=0$,
\begin{equation}\label{parallel}
         \lap d=\Delta d
            =\sum_{i=1}^{n-1}\frac{\kappa_i}{1+d\kappa_i}
            =-d\sum_{i=1}^{n-1}\frac{\kappa_i^2}{1+d\kappa_i}\le0 .
\end{equation}

The function $d-w$ is a supersolution of a linear uniformly elliptic equation near the graph. To see the precise coefficients, set
\[
                 A(q)=I+(p-2)\frac{q\otimes q}{|q|^2}.
\]
Shrink the collar so that $|\nabla w-\nabla d|<1/2$. In its interior $w$ is smooth and $A(\nabla w):D^2w=0$, where the colon denotes matrix contraction. For $h=d-w$,
\[
 A(\nabla w):D^2h+
 \left(\int_0^1 DA(\nabla w+t\nabla h)[\nabla h]\dd t\right):D^2d
               =A(\nabla d):D^2d\le0 .
\]
The first-order coefficients are bounded since $d$ is smooth and the gradient segment avoids zero. By the strong minimum principle either $h=0$ in a connected collar or $h>0$ there. In the latter case the Hopf lemma gives $\partial_\nu h>0$ at the graph, contradicting $\partial_\nu w=1$. Thus $w=d$ in the collar.

In particular, $|\nabla w|=1$ at an interior point of the phase. As in Proposition~\ref{grad}, the maximum principle for a directional derivative makes $w$ affine in the whole phase component containing this point. This component is the intersection of $D$ with the positive half-space of the affine function. It is relatively open and closed in that intersection, which is connected by convexity. Doing this for both signs gives two planes containing the same open graph patch. Their zero planes coincide and their positive sides are opposite, so the two components fill $D$ up to the plane. This proves the assertion.
\end{proof}

\begin{proof}[Proof of Theorem~\ref{main}]
\proofstep{Global minimizers}
Let $u$ be a globally Lipschitz global minimizer with a two-phase point. If it has no interior two-phase point, Proposition~\ref{grad} gives \eqref{caps}. Lemma~\ref{patch} then provides a ball in which the zero set is a single smooth graph. Each point of that graph is an interior two-phase point, a contradiction.

We have now verified the interior contact hypothesis of \cite[Theorem~1.1]{BF26}. The other hypotheses hold because $u$ is globally Lipschitz and is a viscosity solution by \cite[Section~3]{BF24}. The classification in \cite{BF26} gives an admissible two-plane up to translation. Its zero hyperplane contains every $z\in\TP$, so we may use any such point as the center in part~\textup{(i)}.

\proofstep{Local minimizers}
Let $z$ be a two-phase point of a local minimizer. Fix a ball about $z$ on which $u$ has Lipschitz constant $L$. Every sequence $r_j\downarrow0$ has a subsequence for which $u_{z,r_j}$ converges locally uniformly. The limit has Lipschitz constant at most $L$ on all of $\R^n$. By Lemma~\ref{compact} it is a global minimizer with a two-phase point at zero. Part~(i) makes it an admissible two-plane. Thus \eqref{flatness} holds on a sufficiently small scale, and we obtain the graphs in \eqref{graphs}.

Lemma~\ref{slopes} gives the common tangent plane and uniqueness of the blow-up. At a branch point neither slope can exceed the corresponding Bernoulli value, since otherwise the graphs would agree locally. Thus both slopes are critical. Finally, center the graph coordinates at $z=0$. Since $f_+-f_-$ and its gradient vanish at zero, for each fixed $0<\eta<1/3$ we have
\[
  0\le f_+(x')-f_-(x')\le C_{z,\eta}|x'|^{1+\eta}.
\]
Integration over $|x'|<r$ gives $|B_r\cap\{u=0\}|\le C_{z,\eta} r^{n+\eta}$ for all sufficiently small $r$. This proves \eqref{density}.
\end{proof}

\section{An estimate in equatorial bands}\label{bandsec}
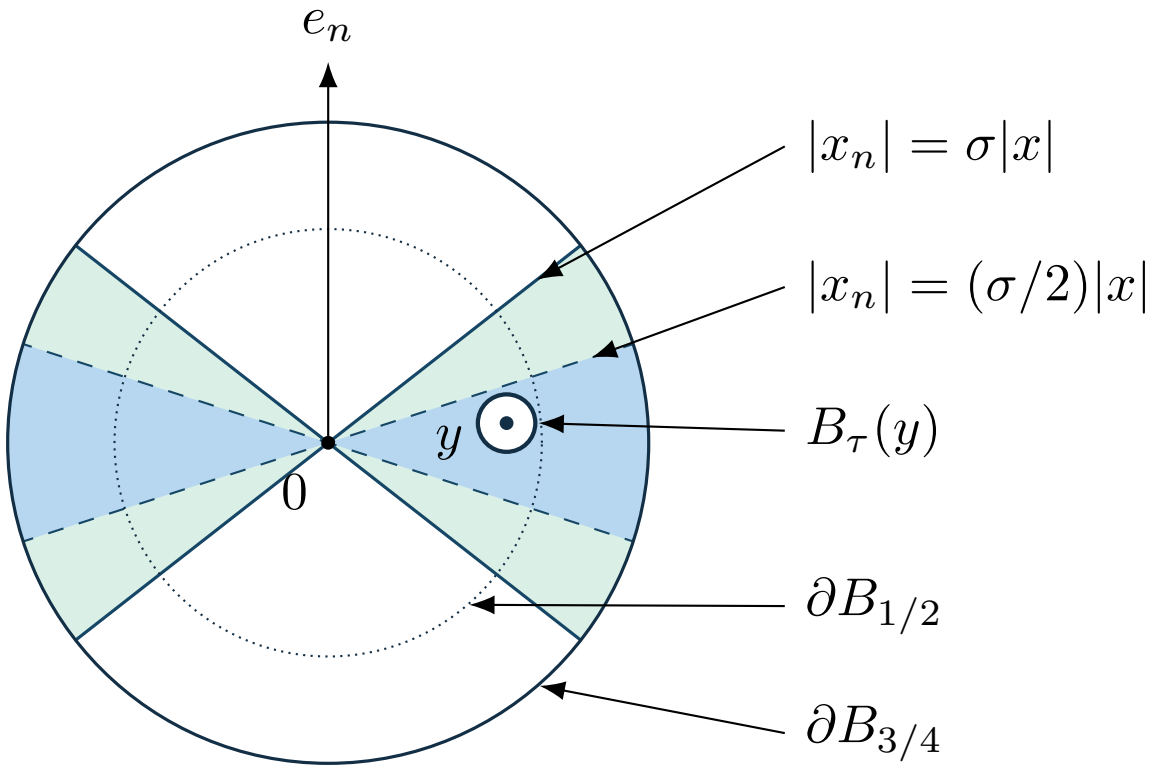
\begin{figure}[htbp]
\centering
\begin{tikzpicture}[x=1cm,y=1cm,>=Latex,every node/.style={font=\small}]
 \begin{scope}
  \clip (0,0) circle (2.12);
  \foreach \i in {0,180}{
   \begin{scope}[rotate=\i]
    \fill[positive] (0,0) -- (38:3) -- (-38:3) -- cycle;
    \fill[negative] (0,0) -- (17.93:3) -- (-17.93:3) -- cycle;
    \draw[bound,semithick] (38:3)--(0,0)--(-38:3);
    \draw[bound,dashed] (17.93:3)--(0,0)--(-17.93:3);
   \end{scope}
  }
 \end{scope}
 \draw[ink,semithick] (0,0) circle (2.12);
 \draw[ink,densely dotted] (0,0) circle (1.4133);
 \draw[->,thin] (0,0)--(0,2.52) node[above] {$e_n$};
 \fill (0,0) circle(1.3pt);
 \node[below left] at (0,-.08) {$0$};
 \fill[white] (1.18,.13) circle (.19);
 \draw[ink,thick] (1.18,.13) circle (.19);
 \fill[ink] (1.18,.13) circle (1.3pt);
 \node[inner sep=0pt] at (.80,0) {$y$};
 \draw[->,thin] (3.02,1.96)--(38:1.75);
 \node[right] at (3.02,1.96) {$|x_n|=\sigma |x|$};
 \draw[->,thin] (3.02,1.03)--(17.93:1.83);
 \node[right] at (3.02,1.03) {$|x_n|=(\sigma/2)|x|$};
 \draw[->,thin] (3.02,.08)--(1.39,.13);
 \node[right] at (3.02,.08) {$B_\tau(y)$};
 \draw[->,thin] (3.02,-1.08)--(-49:1.42);
 \node[right] at (3.02,-1.08) {$\partial B_{1/2}$};
 \draw[->,thin] (3.02,-1.92)--(-49:2.13);
 \node[right] at (3.02,-1.92) {$\partial B_{3/4}$};
\end{tikzpicture}
\caption{A section of the bands in Proposition~\ref{band} after rescaling. For each sign we find a center $y$ in the narrower band inside $\cl{B_{1/2}}$. The wider band leaves room for a ball in that phase. Its radius is exaggerated for clarity.}\label{bandfig}
\end{figure}

The preceding classification describes the phases at small scales. We now give a direct estimate at a prescribed scale, using only local Lipschitz continuity, nondegeneracy and the phase equations. It is motivated by the contrast with the one-phase problem. In dimension seven the positive phase of the singular one-phase minimizer of De Silva and Jerison \cite{DSJ} is a cone over an equatorial band. For a unit vector $e$ and $0<\sigma<1$, write
\[
              \mathcal B_{\sigma,e}=\{x\in\R^n: |x\cdot e|<\sigma |x|\}.
\]
At a two-phase point, both signs must occupy a definite portion of each such band. The axis may be chosen independently at each scale. We locate a point of each sign in a narrower band and use the Lipschitz bound to fit a ball around it (Figure~\ref{bandfig}).

\Needspace{10\baselineskip}
\begin{proposition}[Both phases enter every band]\label{band}
Let $z\in\TP$, $B_r(z)\Subset D$ and $\Lip(u;B_r(z))\le L$. There is a number $\tau=\tau(n,p,\lambda_+,\lambda_-,L,\sigma)>0$ such that each phase contains a ball of radius $\tau r$ in
\[
           \big(B_{3r/4}(z)\setminus\cl{B_{\tau r}(z)}\big)
                          \cap (z+\mathcal B_{\sigma,e})
\]
for every unit vector $e$. In particular,
\begin{equation}\label{bandmass}
     \min_{\pm}\frac{|C_\pm\cap B_r(z)\cap(z+\mathcal B_{\sigma,e})|}
                              {|B_r|}\ge\tau^n .
\end{equation}
\end{proposition}

\begin{proof}
Normalize $z=0$, $r=1$ and $e=e_n$. Let $f$ denote either phase magnitude. We use only $f(0)=0$, $\Lip(f)\le L$, $p$-harmonicity where $f>0$ and the nondegeneracy estimate \eqref{nd},
\[
          \sup_{B_s} f\ge c s\qquad (0<s\le1/2),\qquad 0<c\le L .
\]
The same $c$ may be taken for both signs.

\proofstep{A barrier in a polar cap}
Set
\[
    a=\frac{\sigma}{4},\qquad m=\min(1,p-1),\qquad M=\max(1,p-1),
    \qquad \delta=\frac{a(n-1)m}{6nM}.
\]
In the upper cap $x_n>2a|x|$ consider
\[
                 P(x)=|x|^\delta(x_n-a|x|).
\]
We have $\lap P<0$ there. In fact, write $\ell=|x|$, $\omega=x/\ell$, $s=\omega_n$. The radial derivative is $(1+\delta)\ell^\delta(s-a)>0$. Differentiation gives
\begin{align*}
 \ell^{1-\delta}D^2P
  ={}&-a(1+\delta)\left(I-\omega\otimes\omega+
                           \delta\,\omega\otimes\omega\right)\\
    &+\delta(e_n\otimes\omega+\omega\otimes e_n)
             +\delta s\left(I+(\delta-2)\omega\otimes\omega\right).
\end{align*}
The second line has operator norm at most $3\delta$ since $0<\delta<1$. With $\xi=\nabla P/|\nabla P|$ the eigenvalues of $I+(p-2)\xi\otimes\xi$ lie in $[m,M]$. Hence
\[
  \ell^{1-\delta}|\nabla P|^{2-p}\lap P
        \le -a(n-1)m+3nM\delta<0 .
\]

\proofstep{Comparison and a ball of each sign}
Let $R=1/2$ and let $b$ be the maximum of $f$ on the compact set
\[
                  \{x\in\cl{B_R}: |x_n|\le2a|x|\}.
\]
In the upper cap in $B_R$ we have
\[
                    f(x)\le b+\frac{L}{aR^\delta} P(x).
\]
Indeed the right side is at least $LR$ on the spherical face, at least $b$ on the lateral face and nonnegative at the vertex. A positive maximum of the difference would occur inside the cap at a point of $\{f>0\}$. There the right side, shifted by a constant, would touch a $p$-harmonic function from above with nonzero gradient and strictly negative $p$-Laplacian, a contradiction. Reflection gives the corresponding bound in the lower cap. Combining the caps and the middle region yields
\[
      c\rho\le\sup_{B_\rho} f
             \le b+\frac{L}{a}\rho\left(\frac{\rho}{R}\right)^\delta
                  \qquad (0<\rho<R).
\]
In particular, for
\begin{equation}\label{tauexp}
        \rho=\frac12\left(\frac{ac}{2L}\right)^{1/\delta},
                  \qquad \tau=\frac{\sigma c\rho}{16L},
\end{equation}
a maximizing point $y$ for $b$ satisfies
\[
       f(y)=b\ge c\rho/2,\qquad
       \frac{c\rho}{2L}\le |y|\le\frac12,\qquad
       |y_n|\le\frac{\sigma}{2}|y|.
\]
For $x\in B_\tau(y)$ we have $f(x)\ge b-L\tau>0$ and
\[
             |x_n|-\sigma|x|\le -\frac{\sigma}{2}|y|+(1+\sigma)\tau<0 .
\]
Also $\tau<|x|<3/4$. Rescaling proves the assertion.
\end{proof}

For the rescaled positive phase $C_{+,z,r}=(C_+-z)/r$, disjointness now gives
\[
   \frac{\big|\big(C_{+,z,r}\mathbin{\triangle}\mathcal B_{\sigma,e}\big)
                              \cap B_1\big|}{|B_1|}\ge\tau^n .
\]
The same estimate holds for $C_-$, with the same constant. In particular, if $r_j\downarrow0$ and $e_j$ are arbitrary unit vectors, neither rescaled phase can approach $\mathcal B_{\sigma,e_j}$ in measure on $B_1$. Here we use a single Lipschitz bound on a fixed neighborhood of $z$.

\appendix
\section{An alternative proof of the global classification}\label{other}
We give a proof of Theorem~\ref{main}(i) for minimizers that does not invoke the global classification theorem of \cite{BF26}. The case of the critical gradient bounds follows from Corollary~\ref{local}. For larger slopes we use the expansion at a regular point and consider the first scale on which the minimizer differs from a fixed two-plane by a prescribed amount. The limit at such scales attains both maximal slopes at one point of a common interface. The next lemma gives rigidity in this situation.

We keep the phase costs fixed throughout. In general the substitution $u=a v^+-b v^-$ weights the positive and negative Dirichlet integrals by $a^p$ and $b^p$, respectively. These factors must be retained when the slopes differ.

\subsection{Attainment of both maximal slopes}

\begin{lemma}[Rigidity at a common maximum]\label{maxpatch}
Let $U$ be a globally Lipschitz global minimizer. Suppose the phases share a $C^{1,\eta}$ graph near zero, their respective inward slopes at zero are $a,b>0$, and
\begin{equation}\label{maxcaps}
                  |\nabla U^+|\le a,\qquad |\nabla U^-|\le b
                       \quad\text{a.e. in }\R^n .
\end{equation}
Then $U$ is the two-plane with those slopes and that tangent plane.
\end{lemma}

\begin{proof}
\proofstep{Second derivatives at the interface}
We justify the boundary differentiations needed below. Rotate so that the normal into the positive phase at zero is $e_n$. By boundary regularity \cite{Lieberman}, $U$ is $C^{1,\theta}$ up to the graph on each side for some $\theta>0$. Its vertical derivative is positive and bounded away from zero on both sides in a smaller neighborhood. Introduce coordinates
\[
                 y'=x',\qquad t=U(x),\qquad x_n=h(y',t).
\]
The inverse $h$ is continuous across $t=0$, piecewise $C^{1,\theta}$, and $h_t$ has positive lower and finite upper bounds. In a small cylinder the transformed integral is
\[
 \int\left(F(\nabla' h,h_t)+(p-1)\lambda(t)^p h_t\right)\dd y'\dd t,
 \qquad F(q,s)=(1+|q|^2)^{p/2}s^{1-p},
\]
where $\lambda(t)=\lambda_+$ for $t>0$ and $\lambda(t)=\lambda_-$ for $t<0$. Indeed the Jacobian is $h_t$ and $\nabla U=(-\nabla'h,1)/h_t$. A small smooth compactly supported perturbation of $h$ preserves strict vertical monotonicity and gives a competitor by inversion with unchanged boundary data. Thus
\begin{equation}\label{trans}
 \int \left(DF(\nabla h)+(p-1)\lambda(t)^p e_n\right)
                    \cdot\nabla\phi=0 .
\end{equation}
Uniform ellipticity holds on the gradient range and its convex hull. To check this set $\xi=(q,1)/s$, $G(\xi)=|\xi|^p$. The second variation of $sG(\xi)$ in the direction $(v,r)$ is
\[
               s^{-1} D^2G(\xi)[(v,0)-r\xi,(v,0)-r\xi].
\]
The last coordinate of $\xi$ stays strictly positive, and the linear map $(v,r)\mapsto(v,0)-r\xi$ has a uniformly bounded inverse.

For $i<n$ take a difference quotient of \eqref{trans} in $y_i$ on a smaller cylinder. The term containing $\lambda(t)$ cancels. The quotient solves a homogeneous linear divergence equation with coefficient the average of $D^2F$ along the corresponding gradient segment. Caccioppoli's inequality and the Lipschitz bound for $h$ give a local $H^1$ bound independent of the step. The matrices converge almost everywhere and are uniformly bounded. Passing to the limit gives, weakly across $t=0$,
\[
            \diver(A\nabla h_i)=0,\qquad A=D^2F(\nabla h).
\]
The coefficients are $C^\theta$ up to the plane separately on the two sides. In particular they are uniformly H\"older continuous in the tangential variables, with no continuity in $t$ required. The interior estimate of Dong \cite[Corollary~2.7]{Dong} gives H\"older continuity of $\nabla' h_i$ and of the flux $(A\nabla h_i)_n$ in a smaller cylinder. Since $A_{nn}$ is bounded below, solving for $\partial_t h_i$ gives piecewise H\"older continuity up to the plane. Finally, inside either side \eqref{trans} yields
\[
                  h_{tt}=-\frac{1}{A_{nn}}
                         \sum_{(i,j)\ne(n,n)} A_{ij} h_{ij}.
\]
All derivatives on the right have already been controlled. Hence $h$ and $U$ have continuous second derivatives up to the graph from each side. In particular the common graph is $C^2$.

\proofstep{Opposite curvatures}
Let $(w,m)$ be $(U^+,a)$ or $(U^-,b)$. Fix the inward unit normal $\nu$ of this phase at zero. The nonnegative function
\[
                            m-\partial_\nu w
\]
vanishes at zero and solves the linearized equation in a collar. Here $\nu$ in the derivative is the fixed vector at zero. The nonzero gradient and $C^2$ regularity give uniform ellipticity and bounded first-order coefficients. Thus $w_{\nu\nu}(0)\le0$, with strict inequality unless $\partial_\nu w\equiv m$ in the collar, by the strong minimum principle and the Hopf lemma.

Write $\kappa$ for the tangential divergence of the inward unit normal field on the graph at zero. Differentiating $w=0$ along the graph gives $\sum_{\tau} w_{\tau\tau}=m\kappa$ for an orthonormal tangent frame. The phase equation at zero reads
\[
                      (p-1)w_{\nu\nu}(0)+m\kappa=0 .
\]
Both inward curvatures are nonnegative and their sum is zero. Hence $\partial_\nu w\equiv m$ in each collar. The component argument of Proposition~\ref{grad} gives the complementary affine half-spaces.
\end{proof}

\subsection{The first scale at which flatness is lost}
For $u$ as in Theorem~\ref{main}(i), put
\[
                 a=\sup_{C_+}|\nabla u|,\qquad
                 b=\sup_{C_-}|\nabla u|.
\]
If $a\le\lambda_+$ and $b\le\lambda_-$, apply Corollary~\ref{local} on increasing balls about a contact point. The planes agree on the overlaps. Otherwise exchange the signs and their costs so that $a>\lambda_+$.

\proofstep{Approaching both maximal slopes}
By Proposition~\ref{grad}, there are regular interior two-phase points $z_j$ with inward slopes $a_j,b_j$ satisfying
\[
               a_j\longrightarrow a,\qquad
               a_j^p-b_j^p=\lambda_+^p-\lambda_-^p .
\]
The identity follows from Lemma~\ref{slopes}. Since $b_j\le b$, we have
\[
               b^p\ge a^p-\lambda_+^p+\lambda_-^p>\lambda_-^p .
\]
Starting instead with the negative sign gives $a^p\ge b^p-\lambda_-^p+\lambda_+^p$. Thus $a,b$ satisfy \eqref{law}, and $b_j\to b$.

\proofstep{A uniform expansion at the center}
Set $H=a x_n^+-b x_n^-$ and fix a sufficiently small $\ve_0>0$. If $v$ is a minimizer on $B_1$ with $0\in\partial\{v>0\}\cap\partial\{v<0\}$ and
\[
                   E=\|v-H\|_{L^\infty(B_1)}\le\ve_0 ,
\]
then its tangent $H_v$ at zero is unique and, for some $C,\gamma>0$,
\begin{equation}\label{center}
                 \|v-H_v\|_{L^\infty(B_r)}
                         \le C E r^{1+\gamma}\qquad (0<r\le1).
\end{equation}
Indeed, \cite[Theorem~4.1]{BF24} reduces the rescaled error by a factor $\rho^\gamma$ at relative radius $\rho\in(0,1)$ and bounds the changes in slope and normal by $C$ times the current error. Choose a closed interval about $a$ contained in $(\lambda_+,\infty)$ and use the flatness constants for this interval. By \eqref{law}, the negative slope is a smooth function of the positive slope there. Take $\ve_0$ so small that $C\ve_0/(1-\rho^\gamma)$ is less than the distance from $a$ to the ends of the chosen slope interval. At step $k$ the error and the sum of all subsequent changes are bounded by $C E\rho^{k\gamma}$. This proves \eqref{center} at $r=\rho^k$, and inclusion gives the intermediate radii.

\proofstep{Excluding a first departure}
Translate and rotate $u$ about $z_j$ to obtain $v_j$ with tangent at zero
\[
                H_j=a_j x_n^+-b_j x_n^-,\qquad H_j\longrightarrow H.
\]
Fix $0<\ve<\ve_0$ and let
\[
                  D_j(r)=r^{-1}\|v_j-H\|_{L^\infty(B_r)} .
\]
Then $D_j$ is continuous and $D_j(0+)=\|H_j-H\|_{L^\infty(B_1)}<\ve/2$ for large $j$. If $D_j<\ve$ at all scales for one such $j$, applying \eqref{center} to $v_j(R\,\cdot\,)/R$ gives
\[
             \|v_j-H_j\|_{L^\infty(B_s)}
                         \le C\ve\, s^{1+\gamma}R^{-\gamma}
                        \qquad (0<s<R).
\]
Letting $R\to\infty$ finishes the proof in this case.

Otherwise let $R_j$ be the first radius with $D_j(R_j)=\ve$ and put $U_j=v_j(R_j\,\cdot\,)/R_j$. By Lemma~\ref{compact} a subsequence tends locally uniformly to a globally Lipschitz global minimizer $U$ with two-phase contact at zero. Each $U_j^+$ is $a$-Lipschitz and each $U_j^-$ is $b$-Lipschitz, since the gradients of the phase magnitudes vanish almost everywhere off their respective phases. These bounds pass to the limit, giving \eqref{maxcaps}. Furthermore
\[
    \|U-H\|_{L^\infty(B_1)}=\ve,\qquad
    \|U-H\|_{L^\infty(B_r)}\le C\ve\,r^{1+\gamma}\quad(0<r\le1).
\]
Indeed $D_j(R_j)=\ve$ gives the equality by uniform convergence on $\cl{B_1}$. For the inequality, \eqref{center} applied to $U_j$ with tangent $H_j$ gives
\[
   \|U_j-H\|_{L^\infty(B_r)}
     \le C\ve\,r^{1+\gamma}+r\|H_j-H\|_{L^\infty(B_1)}.
\]
Pass to the limit at each fixed $r$. Thus $U$ has tangent $H$ and regular graphs near zero. As $a>\lambda_+$, Lemma~\ref{slopes} forces the graphs to coincide near zero. Lemma~\ref{maxpatch} now gives $U=H$ everywhere, contradicting the first equality. This proves the classification.\hfill$\square$

\section*{Acknowledgments}
The author thanks Sharif University of Technology for financial support of this research.

\par\smallskip\noindent\textbf{Acknowledgment of AI assistance.}
This work builds on the author's joint research with Morteza Fotouhi \cite{BF24,BF26}. The author used OpenAI's ChatGPT to explore proof strategies, check calculations and revise the exposition. Its assistance included developing the flux and perimeter comparison in Lemma~\ref{calibration}, the gradient reduction in Section~\ref{reduction} and the ordered replacements and contact estimates in Section~\ref{geometry}. ChatGPT also helped refine the graph and distance arguments in Section~\ref{rigid}, the barrier estimates in Proposition~\ref{band} and the alternative classification proof in Appendix~\ref{other}. It assisted with drafting the text and preparing the figures and the \LaTeX{} source. The author has independently verified all proofs, calculations and references and assumes full responsibility for the mathematical correctness, originality and content of this article.

\Needspace{.66\textheight}

\end{document}